\documentclass{amsart}
\usepackage{amsmath,amsthm,amsfonts,amssymb}
\usepackage{mathrsfs}
\usepackage[sans]{dsfont}
\usepackage{stmaryrd}
\usepackage{mathtools}
\usepackage{subfiles}
\usepackage{fullpage}
\usepackage{tikz}
\usepackage{float}
\usepackage{cancel}
\usepackage{xcolor}
\usepackage{xspace}
\usepackage{setspace}
\usepackage{calligra}
\usepackage{MnSymbol}
\usepackage[all]{xy}
\usepackage{thmtools}
\usepackage[shortlabels]{enumitem}
\usepackage{hyperref}
\usepackage[capitalize]{cleveref}

\usetikzlibrary{shapes.geometric}
\usetikzlibrary{calc}

\newtheorem{thm}{Theorem}[section]
\newtheorem{lem}[thm]{Lemma}
\newtheorem{cor}[thm]{Corollary}
\newtheorem{prop}[thm]{Proposition}

\newtheorem{conj}[thm]{Conjecture}

\newtheorem*{thm*}{Theorem}
\newtheorem*{lem*}{Lemma}
\newtheorem*{cor*}{Corollary}
\newtheorem*{prop*}{Proposition}
\newtheorem*{fact*}{Fact}
\newtheorem*{conj*}{Conjecture}
\newtheorem*{clm*}{Claim}

\theoremstyle{definition}
\newtheorem{defn}[thm]{Definition}
\newtheorem{ex}[thm]{Example}

\newtheorem*{defn*}{Definition}
\newtheorem*{ex*}{Example}
\newtheorem*{xca*}{Exercise}
\newtheorem*{axiom*}{Axiom}

\theoremstyle{remark}
\newtheorem{rmk}[thm]{Remark}

\newtheorem{ques}[thm]{Question}

\newtheorem*{rmk*}{Remark}
\newtheorem*{setup*}{Setup}
\newtheorem*{cond*}{Condition}
\newtheorem*{cst*}{Construction}
\newtheorem*{obs*}{Observation}
\newtheorem*{ques*}{Question}

\numberwithin{equation}{section}

\newlist{thmlist}{enumerate}{1}
\setlist[thmlist]{label=(\roman{thmlisti}),
                  ref=\thethm.(\roman{thmlisti}),
                  noitemsep}
                  
\Crefname{listthm}{Theorem}{Theorems}
\Crefname{listlem}{Lemma}{Lemmas}
\Crefname{listprop}{Proposition}{Propositions}
\Crefname{listcor}{Corollary}{Corollaries}
\Crefname{listfact}{Fact}{Facts}
\Crefname{listconj}{Conjecture}{Conjectures}
\Crefname{listclm}{Claim}{Claims}

\addtotheorempostheadhook[thm]{\crefalias{thmlisti}{listthm}}
\addtotheorempostheadhook[lem]{\crefalias{thmlisti}{listlem}}
\addtotheorempostheadhook[prop]{\crefalias{thmlisti}{listprop}}
\addtotheorempostheadhook[cor]{\crefalias{thmlisti}{listcor}}
\addtotheorempostheadhook[fact]{\crefalias{thmlisti}{listfact}}
\addtotheorempostheadhook[clm]{\crefalias{thmlisti}{listclm}}
\addtotheorempostheadhook[conj]{\crefalias{thmlisti}{listconj}}

\DeclareMathOperator{\ann}{Ann}

\DeclareMathOperator{\hght}{ht}

\DeclareMathOperator{\rk}{rank}
\DeclareMathOperator{\SHom}{\mathscr{H}\text{\kern -3pt {\calligra\large om}}\,}
\DeclareMathOperator{\SKer}{\mathscr{K}\text{\kern -3pt {\calligra\large er}}\,}
\DeclareMathOperator{\SDer}{\mathscr{D}\text{\kern -2pt {\calligra\large er}}\,}
\DeclareMathOperator{\SEnd}{\mathscr{E}\text{\kern -3pt {\calligra\large nd}}\,}
\DeclareMathOperator{\SSym}{\mathscr{S}\text{\kern -3pt {\calligra\large ym}}\,}

\DeclareMathOperator{\supp}{Supp}

\newcommand{\mbb}[1]{\mathbb{#1}}
\newcommand{\CC}{\mbb{C}}

\newcommand{\NN}{\mbb{N}}

\newcommand{\mf}[1]{\mathfrak{#1}}
\newcommand{\mm}{\mf{m}}

\newcommand{\mfc}{\mf{c}}

\newcommand{\mfn}{\mf{n}}

\newcommand{\mrm}[1]{\mathrm{#1}}

\newcommand{\mH}{\mrm{H}}

\newcommand{\mcal}[1]{\mathcal{#1}}

\newcommand{\cL}{\mcal{L}}

\newcommand{\seq}[3][1]{#2_{#1},\dots,#2_{#3}}
\newcommand{\pseq}[4][1]{#2_{#1}^{#4},\dots,#2_{#3}^{#4}}

\newcommand{\hxd}{h_{\underline{x}}^d}
\newcommand{\hhxd}{\underline{h}_{\underline{x}}^d}

\DeclarePairedDelimiter\ceil{\lceil}{\rceil}

\DeclarePairedDelimiter\ps{\llbracket}{\rrbracket}
\DeclarePairedDelimiter\set{\{}{\}}

\makeatletter
\renewcommand*{\eqref}[1]{%
  \hyperref[{#1}]{\textup{\tagform@{\ref*{#1}}}}%
}
\makeatother

\definecolor{zhan}{rgb}{0.0, 0.44, 1.0}

\hypersetup{
  colorlinks = true,
  allcolors = zhan
}

\newcommand{\sz}{\mathsf{size}}
\DeclareMathOperator{\ara}{ara}

\newcommand{\ugr}{upper growth rate\xspace}

\newcommand{\ThmLD}{Let $(R,\mm)$ be a noetherian local ring and $P$ a prime ideal of $R$ such that $\dim R/P=1$. Suppose that there is a positive integer $c$ such that $P^{(cn)}\subseteq P^n$ for all sufficiently large $n$. Then $\sz(P)=\hght(P)$.}
\newcommand{\PropSS}{
Let $(R,\mm)$ be a noetherian principal local ring and let $I\subseteq R$ be a proper ideal such that $R/I$ has finite length, and let $D=\ell_R(R/I)$. Let $M$ be a nonzero finite-length $R$-module. Then
$$
\cL_I(M) = \max\{ \nu(M), \left\lceil\frac{\ell(M)}D\right\rceil \},
$$
where $\nu(M)$ is the minimal number of generators of $M$.
}
\newcommand{\ThmDim}{
Suppose that $(R,\mm)$ is a noetherian local ring of dimension $1$. Then there exists a positive constant $C$, depending only on $R$, such that for every ideal $I\subseteq R$, every finitely generated $R$-module $M$ of finite $I$-quasilength, and every positive integer $n$, we have
\[
Cn\cL_I(M) \leqslant \cL_I\bigl(M^{\oplus n}\bigr) \leqslant n\cL_I(M).
\]
}
\begin{document}

\title{Size and quasilength}
\author{Zhan Jiang}
\email{{\color{zhan}zoeng@umich.edu}}


\begin{abstract}
Hochster and Huneke introduced quasilength in their study of top local cohomology and the Direct Summand Conjecture, which is now a theorem. We introduce \emph{size}, an invariant of ideals defined asymptotically using quasilength, and show that, in noetherian rings, it lies between superheight and arithmetic rank. We also study the failure of exact additivity of quasilength and prove that a weakened version of additivity that we introduce, called \emph{uniform asymptotic additivity}, holds for noetherian local rings of dimension $1$. 
\end{abstract}

\maketitle

\section{Introduction}
Mel Hochster and Craig Huneke introduced $I$-quasilength in \cite{Hochster2009}. Let $I=(\seq{x}{d})$ be an ideal of a ring $R$, and let $M$ be a finitely generated $R$-module such that $I^nM=0$ for some positive integer $n$. The \emph{$I$-quasilength} of $M$ is the least number of factors in a finite filtration of $M$ whose factors are cyclic modules that are homomorphic images of $R/I$. When $I$ is maximal, this agrees with ordinary module length. In general, however, quasilength need not be additive, even for the direct sum of two copies of the same module; see \cref{rmk-M2}.

Hochster and Huneke used the notion of quasilength to define two nonnegative real numbers $\hxd(R)$ and $\hhxd(R)$, called \emph{$h$-content} and \emph{$\underline{h}$-content} respectively, that are intended heuristically as ``measures'' of the local cohomology module $\mH_I^d(R)$ where $I=(\seq{x}{d})$. See \cite[Section 2]{Hochster2009} for more discussion. It is shown that $0\leqslant \hhxd(R)\leqslant \hxd(R)\leqslant 1$ (\cite[Proposition 2.1]{Hochster2009}) and $\hxd(R)=1 \iff \hhxd(R)=1$ (\cite[Theorem 3.8(b)]{Hochster2009}). Hochster and Huneke also show that in the positive prime characteristic case, $\hxd(R)=\hhxd(R)$ and that $\hxd(R)$ must be either 0 or 1 \cite[Theorem 3.9]{Hochster2009}. It is an open question whether contents depend on the choice of $d$ generators of a fixed ideal. However, whether the content is 1 does not depend on the choice of generators of that ideal \cite[Theorem 3.8(a)]{Hochster2009}. It is conjectured in \cite{Hochster2009} that every system of parameters of a local ring has content 1, which implies the direct summand conjecture (see \cite[Remark 4.8]{Hochster2009} for details).  Although the direct summand conjecture is now a theorem, the corresponding conjecture about content is still open, even in Krull dimension 3. The content $\hxd(R)$ is the value of the limit $\lim\limits_{t\to\infty} \dfrac{\cL_I(R/I_{t})}{t^d}$ where $I_{t}:=(\pseq{x}{d}{t})$ (\cite[Theorem 2.4]{Hochster2009}). When the content is zero, one can study how rapidly the sequence $\set{\cL_I(R/I_t)}_t$ grows. We define the \emph{size} of $I$ to record the \ugr of this sequence. More precisely, the size of $I$ can be defined as
  \[
    \sz_R(I) = \inf \{s\geqslant 0 \mid \limsup_{t\to\infty} \frac{\cL_{I}(R/I_{t})}{t^s}<+\infty\}.
  \]
See \cref{defn-size,rmk-37}. This gives information that content alone does not capture. The ideals $I_t$ depend on the chosen generators $\seq{x}{d}$. However, the \ugr of $\set{\cL_I(R/I_t)}_t$ depends only on $I$ and the ambient ring $R$; see \cref{rmk-37}.

We study size in detail in \cref{size}. It depends only on the radical of the ideal (\cref{sz-prop-invradical}) and is unchanged when we quotient by finitely many nilpotent elements (\cref{lem:one-nil}). The size of an ideal in a noetherian ring is bounded below by its superheight and above by its arithmetic rank (\cref{cor-spht}, \cref{rmk-ara}). Both inequalities can be strict; we discuss examples in \cref{sn-ConjAndT}. For a prime ideal $P$ in a noetherian local ring $R$ with $\dim(R/P)=1$, we prove the following theorem.
\begin{thm*}[\cref{sz-thm-ld}]
  \ThmLD
\end{thm*}

We conjecture that, in a regular local ring, the size of every prime ideal equals its height (\cref{conj-szht}). In \cref{sn-ConjAndT}, we discuss this conjecture and related questions about size. Some of these questions are answered, at least in part, in \cite{hochster2026}.

In \cref{sn-quasi}, we study the failure of additivity of quasilength. Generalizing the calculation in \cite[Example 3.5]{Hochster2017}, we obtain the following formula for finite-length modules over noetherian principal local rings.
\begin{thm*}[\cref{thm-quasilength-dvr}]
\PropSS
\end{thm*}
\cref{rmk-M2} based on this theorem also gives a negative answer to \cite[Conjecture 6.2.2]{jiang2021}. In \cref{rmk-M2}, the quasilength of the direct sum is only one less than the sum of the quasilengths of its summands. This suggests studying how quasilength behaves under repeated direct sums and leads to the following theorem.
\begin{thm*}[\cref{qsl-thm-EquivalenceDimOne}]
  \ThmDim
\end{thm*}

\paragraph{\textbf{Use of AI}} The author used ChatGPT and Gemini during the preparation of this paper. In particular, AI assistance helped discover and formulate \cref{thm-quasilength-dvr} by generalizing an earlier result of the author. These tools were also used for proofreading, checking edge cases, and refining the exposition and \LaTeX{} formatting. All mathematical statements and proofs have been independently verified by the author, who takes full responsibility for the content of the paper.

\section{Preliminaries}
We discuss some basics about quasilength.
\begin{defn}
  Let $R$ be a ring, $M$ an $R$-module, and $I$ an ideal of $R$. An \emph{$I$-filtration} of $M$ is a filtration of $M$ in which the factors are nonzero cyclic modules killed by $I$. The \emph{length} of an $I$-filtration is the number of factors in this filtration.
\end{defn}
Using $I$-filtrations, we define quasilength:
\begin{defn}[\cite{Hochster2009}]
  Let $R$ be a ring, $M$ an $R$-module, and $I$ an ideal of $R$. We say that $M$ has \emph{finite $I$-quasilength $h$}, denoted by $\cL_I(M)=h$, if $h$ is the minimum length of an $I$-filtration of $M$. If there is no finite $I$-filtration, then we say $\cL_I(M)=+\infty$.
\end{defn}

Here are some properties that will be used later.
\begin{prop}(\cite[Proposition 1.1]{Hochster2009}) \label{prop-ql}
  Let $R$ be a ring, $I$ a finitely generated ideal of $R$ and $M$ an $R$-module.
  \begin{thmlist}
  \item $M$ has finite $I$-quasilength if and only if $M$ is finitely generated and killed by a power of $I$. In fact, $\nu(M) \leqslant \cL_I(M)$, and $I^{\cL_I(M)}$ kills $M$.\label{propql1}
  \item Assume that $0\rightarrow M'\rightarrow M\rightarrow M''\rightarrow 0$ is exact. If $M'$ and $M''$ have finite $I$-quasilength then so does $M$, and $\cL_I(M)\leqslant \cL_I(M')+\cL_I(M'')$. If $M$ has finite $I$-quasilength then $M''$ does as well, and $\cL_I(M'')\leqslant\cL_I(M)$.\label{propql2}
  \item If $S$ is an $R$-algebra then $\cL_{IS}^S(S\otimes_RM)\leqslant \cL_I^R(M)$.\label{propql3}
   \end{thmlist}
\end{prop}

If one has a filtration $0=M_0\subseteq M_1 \subseteq \cdots \subseteq M_m=M$ of $M$ over $R$ such that each factor is finitely generated and killed by $I$, one can always refine it to be an $I$-filtration. For example, suppose that $I^nM=0$ for some positive integer $n$. Two natural filtrations of $M$ are
\[
0=I^nM\subseteq I^{n-1}M\subseteq\cdots\subseteq M
\]
and
\[
0=\ann_M R\subseteq\ann_M I\subseteq\cdots
\subseteq\ann_M I^n=M.
\]
If the factors in one of these filtrations are finitely generated, that filtration can be refined to a finite $I$-filtration and hence gives an upper bound for $\cL_I(M)$. This finite generation is automatic when $M$ is noetherian. The resulting bounds (see \cite[Proposition 1.1(f)]{Hochster2009}) need not be exact, as the following example shows.
\begin{ex}(\cite[Example 1.4]{Hochster2009})
Let $K$ be an infinite field and let $S=K[s,t,u,v]$ be a polynomial ring. Set $R=S/\mf{A}$, where $\mf{A}=\set{uvs,uvt,v^2s,v^2t}S$ is the product of the ideals $(u,v)S$ and $(vs,vt)S$. Let $x_1=vs$ and $x_2=vt$. Let $I=(x_1,x_2)R$. Then $I^2=0$. We can see that $\cL_I(R)=2$ using the filtration $0\subseteq vR \subseteq R$. We have
    \begin{itemize}
        \item $\nu(R/I)+\nu(I/I^2)=1+2=3$, and
        \item $\nu(R/\ann_RI)+\nu(\ann_R I)=1+2=3$.
    \end{itemize}
\end{ex}

 The following proposition gives a direct quasilength bound
for module quotients defined by monomial ideals.
\begin{prop}(\cite[Proposition 1.2]{Hochster2009})\label{prop-hh}
  Let $R$ be a ring, $I$ a finitely generated ideal of $R$ and $M$ an $R$-module. Suppose that $I=(\seq{x}{d})$. Let $\mathfrak A$ be an ideal generated by a set of monomials in $\seq{x}{d}$ containing a power of every $x_j$, and suppose that the number of monomials in the $x_j$ not formally in $\mathfrak A$ is $a$. Let $\mathfrak B$ be another such ideal such that the number of monomials not formally in $\mathfrak B$ is $b$. Suppose that every generator of $\mathfrak B$ is formally in $\mathfrak A$. Then $\cL_I(\mathfrak A M/\mathfrak B M)\leqslant (b-a)\nu(M/IM)$.
\end{prop}

\section{Size}\label{size}
Let $R$ be a ring and let $I$ be an ideal of $R$. We always assume that $I$ is finitely generated. We study how $\set{\cL_I(R/I^t)}_t$ grows as $t\to\infty$. It follows from \cref{prop-hh} that if $I$ has $d$ generators, then $\cL_I(R/I^t)\leqslant \binom{d+t-1}{t-1}$, which is asymptotic to $t^d/d!$. In particular, $\binom{d+t-1}{t-1}=O(t^d)$ as $t\to\infty$.

\begin{rmk}[The growth notations: $O, \Theta$, and $o$]\label{rmk-bigo}
Let $f(n),g(n)$ be two positive real functions defined for positive integers. One writes $f(n)=O(g(n))$ if $f(n)$ is at most a positive constant multiple of $g(n)$ for all sufficiently large values of $n$. Equivalently, $f(n)=O(g(n))$ if there exists a positive real number $C$ such that $f(n)\leqslant C \cdot g(n) $ for all positive integers $n$. If $f(n)$ and $g(n)$ bound each other up to a multiple for all sufficiently large $n$, i.e., $f(n)=O(g(n))$ and $g(n)=O(f(n))$, then we write $f(n)=\Theta(g(n))$ (or, equivalently, $g(n)=\Theta(f(n))$). One writes $f(n)=o(g(n))$ if $\lim\limits_{n\to\infty} f(n)/g(n)=0$.
\end{rmk}

We are ready to give the definition of the size of an ideal.
\begin{defn}\label{defn-size}
Let $R$ be a ring and let $I$ be a finitely generated ideal. We define the \emph{size} of $I$ to be
  \[
    \sz_R(I) = \inf \{s\geqslant 0 \mid \limsup_{t\to\infty} \frac{\cL_{I}(R/I^{t})}{t^s}<+\infty\}.
  \]
  We also write $\sz(I)=\sz_R(I)$ if the ambient ring $R$ is clear in the context.
\end{defn}

When $I=R$, the quotient module is always zero and the size is trivially zero. For a proper ideal $I$, the bound above shows that, if $I$ has $d$ generators, then $\cL_I(R/I^t)=O(t^d)$. Consequently, $\sz(I)\leqslant\nu(I)$.

For the sake of simplicity, for any nonnegative sequence $\set{a_t}_t$, we shall call
\[
    \inf \{s\geqslant 0 \mid \limsup_{t\to\infty} \frac{a_t}{t^s}<+\infty\}
\]
the \emph{\ugr} of the sequence $\set{a_t}_t$. The following are elementary facts. We provide a proof for completeness.
\begin{lem}\label{lem-g}
    Let $\set{a_t}_t,\set{b_t}_t$ be two sequences of nonnegative numbers.
    \begin{thmlist}
        \item If there exists a constant $C>0$ such that $a_t\leqslant C\cdot b_t$ for $t\gg 0$, then the \ugr of $\set{a_t}$ is at most that of $\set{b_t}$\label{lem-g1}.
        \item If there exists a positive integer $d$ such that $a_t\leqslant b_{dt}$ for $t\gg 0$, then the \ugr of $\set{a_t}$ is at most that of $\set{b_t}$.\label{lem-g2}
    \end{thmlist}
\end{lem}
\begin{proof}
Let $\gamma$ be the \ugr of $\set{b_t}$. If $\gamma=+\infty$ there is nothing to prove. We shall work with $\gamma$ finite. Fix any $s>\gamma$. Then  $\limsup_{t\to\infty}\frac{b_t}{t^s}<\infty$.

    \ref{lem-g1}: since $a_t\leqslant C\cdot b_t$ for $t\gg 0$, we have
    \[
    \limsup_{t\to\infty} \frac{a_t}{t^s} \leqslant C\cdot \limsup_{t\to\infty} \frac{b_t}{t^s} <+\infty
    \]
    which shows that the \ugr of $\set{a_t}$ cannot exceed $s$.

    \ref{lem-g2}: by \ref{lem-g1}, the \ugr of $\set{a_t}_t$ is at most that of $\set{b_{dt}}_t$. We only need to show that the \ugr of $\set{b_{dt}}_t$ is no larger than that of $\set{b_t}_t$. Note that we have 
    \[
    \sup_{j\geqslant t} \set{\dfrac{b_{dj}}{(dj)^s}}  \leqslant \sup_{j\geqslant t} \set{\dfrac{b_j}{j^s}} 
    \implies \limsup_{t\to\infty} \dfrac{b_{dt}}{t^s}  \leqslant d^s\cdot \limsup_{t\to\infty} \dfrac{b_t}{t^s} <+\infty
    \]
    as desired.
\end{proof}

We next show that the size of a finitely generated ideal depends only on its radical. We begin by comparing quasilengths with respect to ideals having the same radical.

\begin{lem}\label{pre-lem-Radicals}
  Let $R$ be a ring. Suppose that two finitely generated ideals $I$ and $J$ of $R$ have the same radical ideal, i.e., $ \sqrt{I}=\sqrt{J} $. Then there exist some positive constants $C_1,C_2$ such that for any module $M$ of finite $I$-quasilength, we have
  \[
    C_1\cL_{I}(M)\leqslant \cL_{J}(M)\leqslant C_2\cL_{I}(M).
  \]
\end{lem}
\begin{proof}
If $I=R$, then $M=0$ and there is nothing to prove. Assume that both $I,J$ are proper ideals. There exists some positive integer $n$ such that $J^n\subseteq I$. If $M$ has finite $I$-quasilength, then there is an $I$-filtration. Since $R/J^n\twoheadrightarrow R/I$, each factor in the $I$-filtration is in fact a homomorphic image of $R/J^n$. Thus, $M$ has finite $J$-quasilength and $\cL_J(M)\leqslant \cL_I(M)\cdot \cL_J(R/J^n)$. Write $C:=\cL_J(R/J^n)$. Then $C$ only depends on $I,J$ (and $R$). By symmetry we also have $\cL_I(M)\leqslant D\cdot \cL_J(M)$.
\end{proof}

\begin{prop}\label{size-proplist-RCP}
Let $R$ be a ring. Let $I,J\subseteq R$ be finitely generated ideals with the same radical, i.e., $\sqrt{I}=\sqrt{J}$. Then
  \begin{thmlist}
  \item We can compute the size of $I$ using $\cL_J$, the quasilength with respect to $J$, i.e.,
  \[
    \sz(I) = \inf\set{ s\geqslant 0 \mid \limsup_{t\to\infty} \frac{\cL_{J}(R/I^{t})}{t^s} <\infty}.
  \]\label{size-proplist-Radical}
  \item If $J\subseteq I$, then $\sz(J)\geqslant\sz(I)$. \label{size-proplist-Containment}
  \item For every $h\in\NN^+$, we have $\sz(I^h)=\sz(I)$. \label{size-proplist-Powers}
  \end{thmlist}
\end{prop}
\begin{proof}
  \ref{size-proplist-Radical} is a corollary of \cref{pre-lem-Radicals} and \cref{lem-g1}, since $\cL_I$ and $\cL_J$ bound each other up to constant factors.
  
  \ref{size-proplist-Containment}: Since $J^t\subseteq I^t$, $R/J^t$ surjects onto $R/I^t$. So we have $\cL_J(R/J^t)\geqslant \cL_J(R/I^t)$ by \cref{propql2}. The conclusion follows from \cref{lem-g1} and the fact that we can compute the size of $I$ using $\cL_J$ by \ref{size-proplist-Radical}.

\ref{size-proplist-Powers}: Clearly we have $\sz(I^h)\geqslant\sz(I)$ by \ref{size-proplist-Containment}. The other direction follows from \cref{lem-g2}, or the fact that whenever $s>\sz(I)$, the limit superior 
$$
\limsup\limits_{t\to\infty} \frac{\cL_I(R/I^{ht})}{(ht)^s}=\frac{1}{h^s}\limsup\limits_{t\to\infty} \frac{\cL_I(R/(I^h)^t)}{t^s}
$$
is finite.
\end{proof}

\begin{rmk}\label{rmk-37}
  For any ideal $I=(\seq{x}{d})$ with $d>0$ specified generators, write $I_t=(\pseq{x}{d}{t})R$. By the pigeonhole principle, we have $I^{dt}\subseteq I^{d(t-1)+1}\subseteq I_t\subseteq I^t$, so $\cL_I(R/I^{dt})  \geqslant \cL_I(R/I_t) \geqslant \cL_I(R/I^t) $. By \cref{lem-g}, the \ugr of the sequence $\set{\cL_I(R/I_t)}_t$ is $\sz(I)$. Therefore we see that we can use $I_t$ to calculate the size of $I$. The ideal $I_t$ depends on the chosen generators, so we use this notation only when those generators are explicitly specified.
\end{rmk}

Now we are ready to prove:

\begin{prop}\label{sz-prop-invradical}
Let $R$ be a ring. Let $I,J$ be two finitely generated ideals with the same radical. Then $\sz(I)=\sz(J)$.
\end{prop}
\begin{proof}
Note that there are positive integers $n,m$ such that $I^n\subseteq J$ and $J^m\subseteq I$. By \cref{size-proplist-Containment}, we have $\sz(I^n)\geqslant \sz(J)$ and $\sz(J^m)\geqslant \sz(I)$. By \cref{size-proplist-Powers}, $\sz(I^n)=\sz(I)$ and $\sz(J^m)=\sz(J)$. Therefore, the equality holds.
\end{proof}

\begin{cor}\label{rmk-ara}
Let $R$ be a ring and let $I$ be a finitely generated ideal. Then $\sz(I)\leqslant \ara(I)$.
\end{cor}
\begin{proof}
As mentioned above, we have $\sz(I)\leqslant\nu(I)$, where $\nu(I)$ is the least number of generators of $I$. If $\ara(I)=\infty$, then there is nothing to prove. Otherwise, let $J$ be an ideal such that $\sqrt{I}=\sqrt{J}$ and $J$ is generated by $\ara(I)$ generators. Then by \cref{sz-prop-invradical}, $\sz(I)=\sz(J)\leqslant \nu(J)=\ara(I)$.
\end{proof}

Next we discuss the lower bound for size.
\begin{lem}\label{lem-map}
    Let $R\to S$ be a ring map and let $I$ be a finitely generated ideal of $R$. Then $\sz_R(I)\geqslant \sz_S(IS)$.
\end{lem}
\begin{proof}
    By \cref{propql3}, for any $R$-module $M$ (that has finite $I$-quasilength) we have $\cL_{IS}^S(S\otimes_R M)\leqslant \cL_I^R(M)$. Applying this to the case $M=R/I^t$ we have $\cL_I(R/I^t)  \geqslant \cL_{IS}^S(S/I^tS) $, so $\sz_R(I)\geqslant \sz_S(IS)$ by \cref{lem-g1}.
\end{proof}

\begin{prop}\label{sz-prop-height}
  Let $R$ be a noetherian ring and let $I\subseteq R$ be an ideal. If $P$ is a minimal prime of $I$ with height $h$, then $\sz(I)\geqslant h$.  
\end{prop}
\begin{proof}
  Consider $IR_P$ as an ideal of $R_P$. We know that $\sz_R(I)\geqslant \sz_{R_P}(IR_P)$ by \cref{lem-map}. $IR_P$ is a $PR_P$-primary ideal. Hence, by \cref{size-proplist-Radical}, we can calculate the size of $IR_P$ using its radical ideal $PR_P$. The function $t\mapsto\cL_{PR_P}(R_P/I^tR_P)$ is the Hilbert-Samuel function of $IR_P$, so it agrees with a polynomial of degree $h$ for all sufficiently large $t$. Hence $\sz(IR_P)=h$.
\end{proof}

Let $R$ be a noetherian ring and let $I\subseteq R$ be an ideal. The superheight of a proper ideal $I$ is defined to be the largest height of $IS$ in any noetherian $R$-algebra $S$ where $IS$ is a proper ideal. If $I=R$ we define its superheight to be 0.
\begin{cor}\label{cor-spht}
Let $R$ be a noetherian ring. For any ideal $I$ in $R$, the size of $I$ is at least the superheight.
\end{cor}
\begin{proof} 
If $I = R$ both are 0, so assume that $I \not= R$. Let $I\subseteq R$ be an ideal with superheight $h$. Choose a noetherian $R$-algebra $S$ such that $IS$ is proper and $\hght(IS)=h$, and choose a prime $P$ minimal over $IS$ with $\hght(P)=h$. By \cref{lem-map}, $\sz_R(I)\geqslant \sz_S(IS)$ and by \cref{sz-prop-height} $\sz_S(IS)\geqslant h$.
\end{proof}

Next we show that the size of $I$ does not change if we kill a nilpotent element. Note that we do not assume that $R$ is noetherian.
\begin{lem}\label{lem:one-nil}
Let $R$ be a ring and let $I$ be a finitely generated ideal. Let $f$ be a nilpotent element in $R$. Write $\bar{R}$ for $R/fR$ and $\bar{I}$ for $I\bar{R}$. Then $\sz_{\bar{R}}(\bar{I})=\sz_R(I)$.
\end{lem}
\begin{proof} 
If $I$ is not proper there is nothing to prove since both quantities are zero. Assume that $I$ is proper. By \cref{lem-map} we have $\sz_R(I)\geqslant\sz_{\bar{R}}(\bar{I})$. Let $n = \sz_{\bar{R}}(\bar{I})$. It suffices to show that for any $s>n$ we have $\sz_R(I)\leqslant s$. Fix an $s>n$. Choose a positive integer $h$ such that $f^h=0$. For each positive integer $t$, choose a shortest $\bar{I}$-filtration of $\bar{R}/\bar{I}^t$, and let $a_t$ be its length. Choose elements $\bar{r}_1,\dots,\bar{r}_{a_t}$ such that, if $\bar{J}_i$ is the ideal generated by the first $i$ elements, this filtration is $0=\bar{J}_0\subseteq\bar{J}_1\subseteq\cdots \subseteq\bar{J}_{a_t}=\bar{R}/\bar{I}^t$.

  Put $A=R/I^t$, and choose a lift $r_i\in A$ of each $\bar{r}_i$. We may assume that $\bar{r}_{a_t}=1$ and $r_{a_t}=1$. Let $J_i$ be the ideal of $A$ generated by $r_1,\dots,r_i$. Then $J_0=0$ and $J_{a_t}=A$. Since each factor $\bar{J}_i/\bar{J}_{i-1}$ is killed by $\bar{I}$, we have $IJ_i\subseteq J_{i-1}+fA$. Define
  \[
J_{k,l}=f^{l+1}A+f^lJ_k
\]
for $0\leqslant k\leqslant a_t$ and $0\leqslant l\leqslant h-1$. For $0\leqslant l<h-1$, we have $J_{0,l}=f^{l+1}A=J_{a_t,l+1}$. Moreover, for $1\leqslant k\leqslant a_t$ and $0\leqslant l\leqslant h-1$,
\[
IJ_{k,l}=If^{l+1}A+If^lJ_k \subseteq f^{l+1}A+f^l(J_{k-1}+fA) =f^{l+1}A+f^lJ_{k-1} =J_{k-1,l}.
\]
Since $J_{0,h-1}=0$ and $J_{a_t,0}=A$, concatenating the chains $J_{0,l}\subseteq J_{1,l}\subseteq\cdots \subseteq J_{a_t,l}$ for $l=h-1,\dots,0$ and deleting repetitions gives an $I$-filtration of $A=R/I^t$. Hence $\limsup\limits_{t\to\infty} \dfrac{\cL_I(R/I^t)}{t^s}\leqslant \limsup\limits_{t\to\infty} \dfrac{a_t h}{t^s}$ is finite. We have $\sz_R(I)\leqslant s$ for any $s>n$, so $\sz_R(I)\leqslant n$ as desired.
\end{proof}

\begin{rmk}
  The filtration constructed in the proof is actually an $(I,f)$-filtration.
\end{rmk}

\begin{thm}\label{thm-reducedsize}
  Let $R$ be a ring whose nilradical is finitely generated (for example, $R$ is noetherian). Then for any finitely generated ideal $I$, the size of $I$ does not change when passing to the reduced ring of $R$.
\end{thm}
\begin{proof}
  Let $N\subseteq R$ be the nilradical. If $N=0$, there is nothing to prove; otherwise assume that $N$ is generated by $f_1,\dots,f_k$. Let $R_h=R/(f_1,\dots,f_h)R$ for $1\leqslant h\leqslant k$. Then applying \cref{lem:one-nil} repeatedly, we have $\sz_R(I)=\sz_{R_1}(IR_1)=\cdots =\sz_{R_k}(IR_k)$.
\end{proof}

Repeated application of \cref{lem:one-nil} shows that every finitely generated nilpotent ideal has size zero. The converse does not hold, as the following example shows.
\begin{ex}
    Let $R=k[x]/(x^2-x)$ where $k$ is a field, and let $I=(x)$. Then $I^2=I$, so $\cL_I(R/I^t)=\cL_I(R/I)=1$. The sequence $\set{ \cL_I(R/I^t)}_t$ is a constant sequence and has \ugr zero. So the size of $I$ is zero but $I$ is clearly \emph{not} a nilpotent ideal.
\end{ex}

\begin{thm} \label{sz-thm-ld}
\ThmLD
\end{thm}
\begin{proof}
We always have $\sz(P)\geqslant\hght(P)$. To prove the reverse inequality, we bound $\cL_P(R/P^n)$ for $n\gg 0$. Since $P^{(cn)}\subseteq P^n$, it suffices to bound $\cL_P(R/P^{(cn)})$. We begin with the following filtration of $R/P^{(cn)}$:
  \[
    0\subseteq P^{(cn-1)}/P^{(cn)}\subseteq \cdots \subseteq P^{(2)}/P^{(cn)} \subseteq P/P^{(cn)}\subseteq R/P^{(cn)}.
  \]
Each factor $N_i:=P^{(i)}/P^{(i+1)}$ is a torsion-free $B:=(R/P)$-module, and it admits a filtration with at most $\nu_B(N_i)$ cyclic $B$-factors. Let $x$ be any nonzero parameter of $B$. Since $B$ is a one-dimensional domain with maximal ideal $\mfn=\mm/P$, we have
\[
\nu(N_i)=\dim_{B/\mfn}(N_i/\mfn N_i)\leqslant \ell_B(N_i/xN_i).
\]  

Let $r$ be the rank of $N_i$ over $B$. There is an exact sequence $0\to B^r\to N_i\to T\to 0$, where $T$ has finite length. Tensoring with $B/xB$ gives
\[
0\to 0:_Tx\to (B/xB)^r\to N_i/xN_i\to T/xT\to 0.
\]

Taking lengths gives $\ell_B(N_i/xN_i)=r\cdot\ell_B(B/xB)+\ell_B(T/xT)-\ell_B(0:_Tx)$. Applying length additivity to the exact sequence $0\to 0:_Tx\to T\xrightarrow{x}T\to T/xT\to 0$ gives $\ell_B(0:_Tx)=\ell_B(T/xT)$. Hence, $\ell_B(N_i/xN_i)=\ell_B(B/xB)\cdot\rk_B(N_i)$. The constant $C:=\ell_B(B/xB)$ is independent of $i$. Refining the displayed filtration of $R/P^{(cn)}$ by cyclic $B$-factors gives
\[
\cL_P(R/P^n)\leqslant
\sum_{i=0}^{cn-1}\nu(N_i)\leqslant C\cdot \sum_{i=0}^{cn-1}\rk_B(P^{(i)}/P^{(i+1)})\leqslant C\cdot \ell_{R_P}(R_P/P^{cn}R_P).
\]
  So $\cL_P(R/P^n)$ grows at most as fast as $n^{\hght(P)}$, which shows that $\sz(P)\leqslant\hght(P)$.
\end{proof}

The linear containment condition holds whenever the topology defined by the symbolic powers of $P$ agrees with the $P$-adic topology \cite[Main Theorem 3.3]{Swanson2000}. The question of when these topologies agree is studied in \cite[Proposition 7.1]{hartshorne1970affine} when $\dim(R/P)=1$, and in \cite[Theorem 1]{schenzel1985symbolic} and \cite[Theorem 3.2]{schenzel1986finiteness}. See also \cite[p. 545]{huneke2015uniform}, \cite[Lemma 3 on p.33]{zariski1951theory}, and \cite[Proposition 3.11]{verma1988symbolic}.

\begin{ex}
Let $R=k\ps{x,y,z}$, where $k$ is a field, and let $P$ be the kernel of the map $R\to k\ps{t^6+t^{31},t^8,t^{10}}$ sending $x\mapsto t^6+t^{31}, y\mapsto t^8,z\mapsto t^{10}$. Since $\dim(R/P)=1$, we have $\hght(P)=2$. By \cite{hochster2002comparison}, the linear containment hypothesis of \cref{sz-thm-ld} holds because $R$ is regular and contains a field. Therefore $\sz(P)=2$.
\end{ex}
This answers a question raised in \cite{jiang2021}.

\section{Conjectures and Thoughts}\label{sn-ConjAndT}
The notion of size raises several questions. We begin with some basic ones.
\begin{ques}\label{ques41}
The following questions are stated vaguely and readers are free to interpret them in a suitable context.
\begin{enumerate}
\item Is the size of every ideal an integer?
\item Is the size of an ideal preserved after localization at some maximal ideal? Is it preserved after localization at every maximal ideal?
\item If $R$ is a local ring, is the size of an ideal unchanged after extending it to the completion of $R$ at its maximal ideal?
\item Let $R$ be a finitely generated $k$-algebra with a presentation $R\cong k[\seq{x}{n}]/I$. Is $\sz(I)-\hght(I)$ independent of the chosen presentation? Equivalently, if $R\cong k[\seq{y}{m}]/J$ is another presentation, do we have
  \[
    \sz(I)-\hght(I)=\sz(J)-\hght(J)?
  \]
  This reduces to comparing $I$ in $k[\seq{x}{n}]$ with $(I,t)$ in $k[\seq{x}{n},t]$. We have $\hght(I,t)=\hght(I)+1$, whereas for size we have only the inequality $\sz(I,t)\leqslant\sz(I)+1$.
\end{enumerate}
\end{ques}

The upper bound by arithmetic rank can be strict. For the ideal $I=(xu,yv,xv+yu)$ in the ring $R=A[x,y,u,v]$, where $A$ is any nonzero noetherian commutative ring, Hochster and Zhang show in \cite[Section 4]{Hochster2017} that $\cL_I(R/I_t)=o(t^3)$. In \cite{hochster2026}, we will show that the size of this ideal is $2$, whereas its arithmetic rank is $3$.

The lower bound by superheight can also be strict. Consider the example of Hochster and Zhang in \cite[Proposition 7.5]{Hochster2017}: let $R=\CC\ps{x,y,z,u,v}/(x^3+y^3+z^3,z^2-ux-vy)$ and $I=(x,y)$. They prove that the sequence $x,y$ is a Q-sequence and that $\mrm{superht}(I)=1$. Hence $\sz(I)=2$. Taking $P=\sqrt{I}=(x,y,z)$ gives a prime ideal with the same size and superheight.

This leads us to the following conjecture for regular local rings.
  \begin{conj}\label{conj-szht}
    In a regular local ring $R$, any prime ideal $P$ has $\sz(P)=\hght(P)$.
  \end{conj}

  It is true that for a regular local ring, we have $\hght(P)=\mathrm{superht}(P)$ for any prime ideal $P$. If the regular local ring $R$ has Krull dimension $d$, then the conjecture is true for primes of height $d-1$ by \cref{sz-thm-ld} above. It is also true for primes of height $1$ (because they are principal). Thus the first open case is a prime of height $2$ in a regular local ring of dimension $4$. We can also ask whether \cref{conj-szht} holds for regular rings without assuming locality.

  The preceding example also shows that regularity of the quotient does not force size to equal superheight. Indeed, $R/P\cong\CC\ps{u,v}$ is regular, but $\sz(P)=2$ and $\mrm{superht}(P)=1$. So
  \begin{ques}
  Let $R$ be a regular local ring, and let $P$ be a prime ideal. If $R/P$ has isolated singularities, does there exist a noetherian $R$-algebra $S$ with $PS\neq S$ such that $\hght(PS)=\sz(P)$?
\end{ques}

We also ask how size behaves under intersections.
\begin{ques}
How is the size of $P\cap Q$ related to the sizes of the ideals $P$ and $Q$?
\end{ques}
We give a partial answer to this question in \cite{hochster2026}.

For a concrete calculation, consider the following question.
\begin{ques}\label{ques-minor}
What is the size of the ideal generated by the $2\times 2$ minors of a generic $2\times 3$ matrix over a field?
\end{ques}
Regarding \cref{ques-minor}, let $R=k[x_{11},x_{12},x_{13},x_{21},x_{22},x_{23}]$ and $I:=I_2(\begin{pmatrix} x_{11} & x_{12} & x_{13} \\ x_{21} & x_{22} & x_{23} \end{pmatrix})$.  In every characteristic, the arithmetic rank is $3$ and the superheight is $2$. In characteristic $0$, the arithmetic-rank calculation uses local cohomology, together with the fact that the subalgebra generated by the three minors is a direct summand of $R$. In positive characteristic, the calculation uses \'etale cohomology. In \cite{hochster2026}, we will answer this question in complete generality.

\section{More on Quasilength}\label{sn-quasi}
Quasilength need not be additive on split short exact sequences; see \cite[Example 3.5]{Hochster2017}. In this section, we extend that example to show that additivity can fail even for the direct sum of two copies of the same module (\cref{rmk-M2}). We begin with a case in which quasilength is additive.

\begin{prop}\label{qsl-prop-SpecialCase}
  Let $P$ be a finitely generated prime ideal of a ring $R$ such that $R/P$ is a principal ideal domain. Assume that $M$ is a finitely generated noetherian $P$-torsion module, i.e., there is a power $P^n$ which kills $M$. Assume also that $\mH_{\mm}^0(M)=0$ for any maximal ideal $\mm$ of $R$. Then $\cL_P(M)=\cL_{PR_P}(M_P)=\ell_{R_P}(M_P)$. Consequently, $\cL_P$ is additive on short exact sequences of modules satisfying these hypotheses.
\end{prop}
\begin{proof}
By \cref{propql3}, we have $\cL_P(M)\geqslant\cL_{PR_P}(M_P)$, so it remains to prove the reverse inequality. Let $N = \ann_M P$. Then $N$ is a finitely generated torsion-free $(R/P)$-module, so $N$ is free and we have $\cL_{PR_P}(N_P) = \nu(N_P)=\nu(N)$.

  Note that by \cref{propql2}, $\cL_P(M)\leqslant \cL_P(N)+\cL_P(M/N)$. Since $\cL_P(N)\leqslant \nu(N)=\nu(N_P)=\cL_{PR_P}(N_P)=\ell(N_P)$, we have $\cL_P(M)\leqslant \ell(N_P)+\cL_P(M/N)$. $M/N$ is again finitely generated and $P$-torsion.
  If $\bar{x}\in \mH_{\mm}^0(M/N)$, choose a lift $x\in M$. Then $\mm^k x \subseteq N$ for some $k$, so $\mm^k(Px)=0$. Since $\mH_{\mm}^0(M)=0$, we obtain $Px=0$, hence $x\in N$ and $\bar{x}=0$. So $\mH_{\mm}^0(M/N)=0$. By induction on the least positive integer $e$ such that $P^eM=0$ and the additive property of $\ell$, we conclude that $\cL_P(M)\leqslant \cL_{PR_P}(M_P)=\ell(M_P)$.
\end{proof}

We now return to the failure of additivity. In \cite[Example 3.5]{Hochster2017}, Hochster and Zhang consider $R=k\ps{x}$, $I=(x^2)R$, $M=R/(x)R$, and $N=R/(x^3)R$. Here $\cL_I(M)=1$ and $\cL_I(N)=2$, but $\cL_I(M\oplus N)=2$.

The following theorem gives an explicit formula for the $I$-quasilength of finite-length modules over a noetherian principal local ring. With $D=\ell_R(R/I)$, the formula applies to both the artinian and discrete valuation ring cases. The formula we aim to prove is:
\begin{thm}\label{thm-quasilength-dvr}
\PropSS
\end{thm}

Before going into the proof, we need a lemma.
\begin{lem}\label{lem-horizontal-strip}
Let $(R,\mm)$ be a noetherian principal local ring and assume that $\mm=(x)$. Let $M=\oplus_{i=1}^r R/(x^{a_i})$, where $a_1\geqslant a_2\geqslant\cdots\geqslant a_r\geqslant1$. Write $a_{r+1}=0$. In the artinian case, let $n$ be the least integer such that $\mm^n=0$, and choose the exponents so that $a_1\leqslant n$.
\begin{itemize}
    \item Let $\delta_1,\dots,\delta_r$ be integers that satisfy $0\leqslant\delta_i\leqslant a_i-a_{i+1}$.
    \item Set $ e=\sum_{i=1}^r\delta_i$ and $ b_i=a_i-\delta_i$.
    \end{itemize}
Then there is an exact sequence
$$
0\to \bigoplus_{i=1}^rR/(x^{b_i}) \to M \to R/(x^e) \to 0,
$$
where a summand $R/(x^0)$ is interpreted as the zero module.
\end{lem}

\begin{proof}
Let $u_i$ denote the generator of the summand $R/(x^{a_i})$ in $M$, and put $s_1=0,  s_i=\delta_1+\cdots+\delta_{i-1} $, where $ 2\leqslant i\leqslant r$.
Define $ \varphi:M\longrightarrow R/(x^e) $ by $ \varphi(u_i)=x^{s_i}$.

This map is well-defined. Indeed,
$$
e-s_i=\sum_{j=i}^r\delta_j \leqslant \sum_{j=i}^r(a_j-a_{j+1}) =a_i,
$$
and hence $x^{a_i+s_i}=0$ in $R/(x^e)$. Moreover, $\varphi$ is surjective because $\varphi(u_1)=1$. We will show that the kernel has the desired form.

For $1\leqslant i<r$, define $g_i=x^{\delta_i}u_i-u_{i+1}$, and define $g_r=x^{\delta_r}u_r$. Let $N$ be the submodule generated by $g_1,\ldots,g_r$. In $M/N$, we have $ u_{i+1}=x^{\delta_i}u_i$, and hence $u_i=x^{s_i}u_1$ for every $i$. Thus $M/N$ is generated by $u_1$. Moreover, $ g_r=x^{\delta_r}u_r=x^eu_1=0 $ in $M/N$. Hence there is a surjection $ R/(x^e)\twoheadrightarrow M/N$. Since $\varphi$ kills each $g_i$, it induces a surjection $ M/N\twoheadrightarrow R/(x^e) $ sending $u_1$ to $1$. These maps are inverse to each other. Therefore $M/N\cong R/(x^e)$ and $N=\ker(\varphi)$.

Note that we have $ x^{b_i}g_i=0 $:
\begin{itemize}
    \item  For $i<r$, this follows from $ x^{b_i}g_i = x^{a_i}u_i-x^{b_i}u_{i+1}=0$, because $ b_i=a_i-\delta_i\geqslant a_{i+1} $.
\item The assertion for $g_r$ is immediate.
\end{itemize}
We therefore have a surjection $ \oplus_{i=1}^rR/(x^{b_i}) \twoheadrightarrow\ker(\varphi)$.
The source has length $ \sum_{i=1}^rb_i = \sum_{i=1}^ra_i-e$, which is also the length of $\ker(\varphi)$. Hence the surjection is an isomorphism.
\end{proof}

The partition $\lambda=(a_1,\dots,a_r)$ of $\ell(M)$ is represented by a Young diagram with $a_i$ boxes in row $i$. Set $a_{r+1}=0$, choose integers $\delta_1,\dots,\delta_r$ such that $0\leqslant\delta_i\leqslant a_i-a_{i+1}$, and write $b_i=a_i-\delta_i$.

Removing the rightmost $\delta_i$ boxes from row $i$ leaves a Young diagram, since $ b_i=a_i-\delta_i\geqslant a_{i+1}\geqslant b_{i+1}$, for $i<r$. The removed boxes occupy distinct columns and therefore form a horizontal strip of length $e=\sum_{i=1}^r\delta_i$. By \cref{lem-horizontal-strip}, this removal corresponds to the exact sequence
\[
0\to\bigoplus_{i=1}^r R/(x^{b_i}) \to\bigoplus_{i=1}^r R/(x^{a_i}) \to R/(x^e)\to0.
\]

\begin{ex}
For the partition $(a_1,a_2,a_3)=(5,3,2)$, we choose $(\delta_1,\delta_2,\delta_3)=(2,1,1)$:

\begin{figure}[H]
\centering

\begin{tikzpicture}[
box/.style={
draw,
minimum width=7mm,
minimum height=7mm,
inner sep=0pt
},
removed/.style={
box,
fill=zhan!25 
},
kept/.style={
box,
fill=white
},
every node/.style={font=\small}
]

\node[font=\bfseries] at (1.75,1.1)
{Original partition $\lambda=(5,3,2)$};

\foreach \j in {0,1,2}
\node[kept] at ({0.7*\j},0) {};

\foreach \j in {3,4}
\node[removed] at ({0.7*\j},0) {};

\foreach \j in {0,1}
\node[kept] at ({0.7*\j},-0.7) {};

\node[removed] at (1.4,-0.7) {};

\node[kept] at (0,-1.4) {};
\node[removed] at (0.7,-1.4) {};

\node[anchor=east] at (-0.45,0) {$a_1=5$};
\node[anchor=east] at (-0.45,-0.7) {$a_2=3$};
\node[anchor=east] at (-0.45,-1.4) {$a_3=2$};

\node[anchor=west] at (3.3,0) {$\delta_1=2$};
\node[anchor=west] at (2.0,-0.7) {$\delta_2=1$};
\node[anchor=west] at (1.3,-1.4) {$\delta_3=1$};

\draw[->,very thick] (4.8,-0.7) -- (7.5,-0.7); 
\node[align=center] at (6.15,0) {remove the four\\shaded boxes}; 

\begin{scope}[shift={(9.2,0)}] 

\node[font=\bfseries] at (1.1,1.1)
{Remaining partition $\mu=(3,2,1)$};

\foreach \j in {0,1,2}
\node[kept] at ({0.7*\j},0) {};

\foreach \j in {0,1}
\node[kept] at ({0.7*\j},-0.7) {};

\node[kept] at (0,-1.4) {};

\node[anchor=east] at (-0.45,0) {$b_1=3$};
\node[anchor=east] at (-0.45,-0.7) {$b_2=2$};
\node[anchor=east] at (-0.45,-1.4) {$b_3=1$};

\end{scope}

\node[removed] at (0.5,-2.7) {};
\node[anchor=west,align=left,text width=10.5cm]
at (1.0,-2.7)
{
A shaded box is removed. The operation is allowed because
$\delta_1\leqslant5-3$, $\delta_2\leqslant3-2$, and
$\delta_3\leqslant2-0$. The shaded boxes occupy columns
$4,5,3,$ and $2$, respectively, so no two are in the same column.
};

\node[
draw,
rounded corners,
align=center,
inner sep=7pt,
text width=12cm 
] at (5.7,-4.5) 
{
Here $e=\delta_1+\delta_2+\delta_3=4$. The operation represents
the exact sequence\\
$ 0\to R/(x^3)\oplus R/(x^2)\oplus R/(x) \to R/(x^5)\oplus R/(x^3)\oplus R/(x^2) \to R/(x^4) \to0.
$
};

\end{tikzpicture}
\caption{
Removing an allowed horizontal strip from the Young diagram of
$(5,3,2)$. The inequalities
$\delta_i\leqslant a_i-a_{i+1}$ ensure that the remaining row
lengths form a partition and that the removed boxes lie in distinct
columns.
}
\label{fig:horizontal-strip-example}
\end{figure}
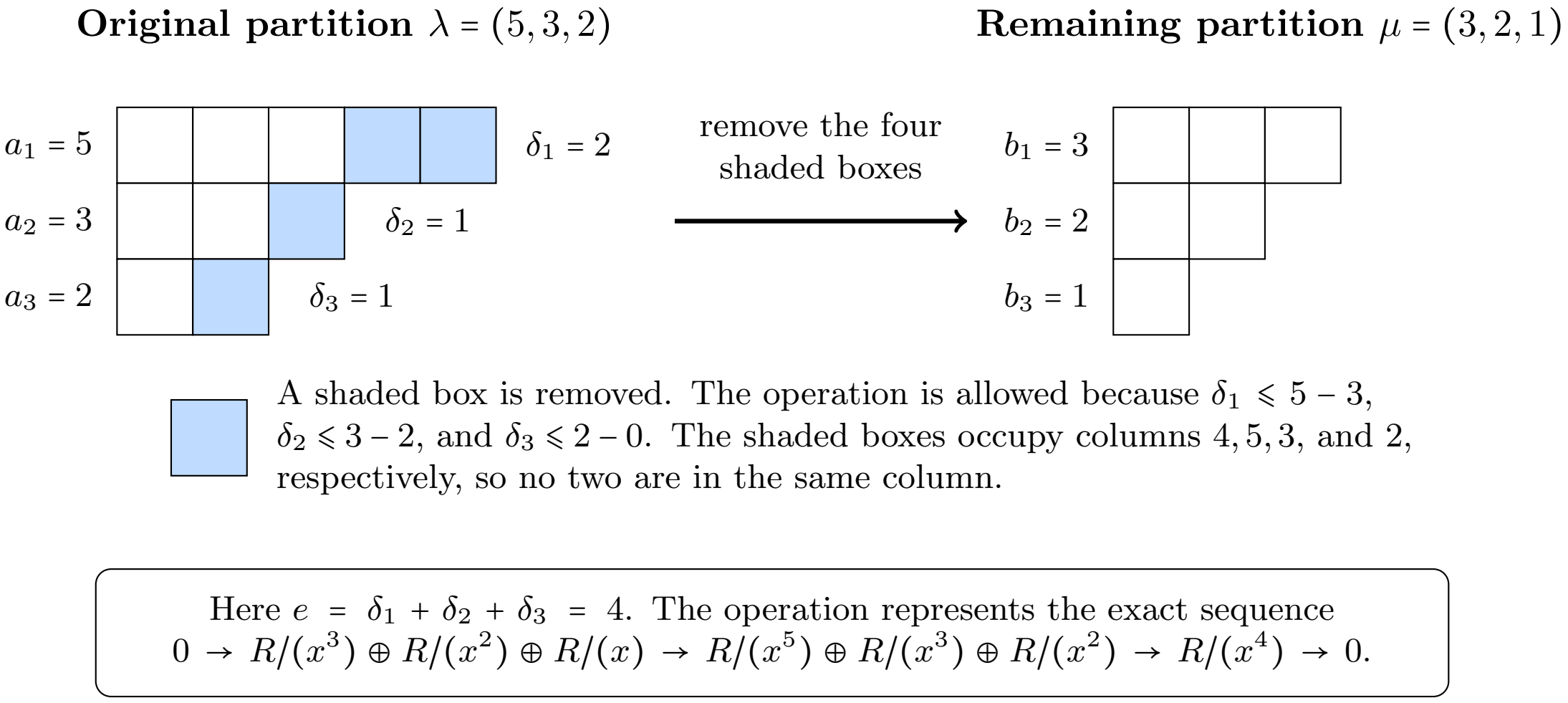

\end{ex}

With $D=\ell(R/I)$ as in \cref{thm-quasilength-dvr}, the horizontal-strip construction allows us to remove $D$ boxes whenever $a_1\geqslant D$. This illustrates the role of $\lceil \ell(M) / D\rceil$ in the formula. The proof below also tracks the number of generators of the remaining module, which accounts for the term $\nu(M)$.

\begin{proof}[Proof of \cref{thm-quasilength-dvr}]
Choose a generator $x$ of $\mm$. In the artinian case, let $n$ be the least positive integer such that $\mm^n=0$. By the structure theorem for modules, write $ M\cong\oplus_{i=1}^rR/(x^{a_i})$, where $ a_1\geqslant\cdots\geqslant a_r\geqslant1$ and, in the artinian case, $a_1\leqslant n$. Set $a_{r+1}=0$. Let $L=\ell(M)=\sum_{i=1}^ra_i$ and $ q=\max\{r,\left\lceil\frac LD\right\rceil\}$. Every factor in an $I$-filtration is cyclic and has length at most $D$. Therefore, $ \cL_I(M)\geqslant r$ and $\cL_I(M)\geqslant\left\lceil\frac LD\right\rceil$. Thus $\cL_I(M)\geqslant q$.

We prove the reverse inequality by induction on $q$. If $q=1$, then $M$ is cyclic and $L\leqslant D$, so $I$ kills $M$ and $\cL_I(M)=1$.

Now suppose that $q>1$. Let $t=\max\{1,L-(q-1)D\}$. Note that $r\leqslant q$. There are two cases:

If $r<q$, then $q=\lceil L/D\rceil$, so $L-(q-1)D\geqslant 1$ and $e:=t=L-(q-1)D$. We claim that $1\leqslant e\leqslant\min\{D,a_1\}$: $e\leqslant D$ because $L\leqslant qD$, and $e=L-(q-1)D\leqslant L-(q-1)\frac Lq=\frac Lq\leqslant a_1$.

Since $ \sum_{i=1}^r(a_i-a_{i+1})=a_1$, we can choose integers $\delta_i$ satisfying $ 0\leqslant\delta_i\leqslant a_i-a_{i+1} $ and $ \sum_{i=1}^r\delta_i=e$. By \cref{lem-horizontal-strip}, there is an exact sequence
$$
0\to N\to M \to R/(x^e)\to 0.
$$
Since $e\leqslant D$, the quotient $R/(x^e)$ is killed by $I$. The module $N$ satisfies $ \ell(N)=L-e\leqslant(q-1)D $. It also satisfies $\nu(N)\leqslant r\leqslant q-1$.

If $r=q$, set $e=\max\{t,a_r\}=\max\{1,L-(q-1)D,a_r\}$. We again claim that $ 1\leqslant e\leqslant\min\{D,a_1\}$. We need to show that each of $\{1,L-(q-1)D,a_r\}$ is at most $\min\{D,a_1\}$. The case $1\leqslant \min\{D,a_1\}$ is trivial. For the rest, since $a_r$ is the smallest exponent, $a_r\leqslant L/r=L/q\leqslant\min\{D,a_1\}$.

Since $L\leqslant qD$,
$$
L-(q-1)D\leqslant L-(q-1)\frac Lq=\frac Lq\leqslant\min\{D,a_1\},
$$
so the claim follows.

Again we can choose integers $\delta_i$ satisfying $0\leqslant\delta_i\leqslant a_i-a_{i+1} $ and $ \sum_{i=1}^r\delta_i=e$. Since $e\geqslant a_r$, we may additionally choose $ \delta_r=a_r$. Again by \cref{lem-horizontal-strip}, there is an exact sequence
$$
0\to N\to M \to R/(x^e)\to0.
$$
Since $e\leqslant D$, the quotient $R/(x^e)$ is killed by $I$. The module $N$ satisfies $\ell(N)=L-e\leqslant(q-1)D$. Moreover, $ \nu(N)\leqslant q-1$ because the choice $\delta_r=a_r$ removes the final summand.

By induction, $ \cL_I(N)\leqslant q-1$. So $\cL_I(M)\leqslant q$, as desired.
\end{proof}

\begin{cor}\label{prop-0707}
Let $R=k\ps{x}$, $\mm=(x)R$, and $I=(x^d)R$ where $d$ is a positive integer. Let $M=R/(x^a)R$ and $N=R/(x^b)R$ where $a,b$ are positive integers. Assume without loss of generality that $a\geqslant b$. Write
  $a = r_a + q_a \cdot d, b = r_b + q_b \cdot d $ where $0<r_a\leqslant d,0<r_b\leqslant d$. By \cref{thm-quasilength-dvr}, we have $\cL_I(M)=\ceil{\frac{a}{d}}=q_a+1$ and $\cL_I(N)=\ceil{\frac{b}{d}}=q_b+1$. Then
  \begin{itemize}
      \item If $r_a+r_b>d$, then $\cL_I(M\oplus N) = \cL_I(M)+\cL_I(N)$. 
      \item If $r_a+r_b\leqslant d$ and at least one of $q_a,q_b$ is positive, then $\cL_I(M\oplus N) = \cL_I(M)+\cL_I(N)-1$. 
      \item If $r_a+r_b\leqslant d$ and $q_a=q_b=0$, then $\cL_I(M\oplus N)=2=\cL_I(M)+\cL_I(N)$.
  \end{itemize}
\end{cor}
\begin{proof}
By \cref{thm-quasilength-dvr}, if $q_a=q_b=0$, then $\cL_I(M)=\cL_I(N)=1$ and $\cL_I(M\oplus N)=2$. Otherwise, we have $\cL_I(M)=q_a+1,\cL_I(N)=q_b+1$ and $\cL_I(M\oplus N)=\lceil \frac{a+b}{d}\rceil=q_a+q_b+\lceil\frac{r_a+r_b}{d}\rceil$, which is exactly the statement of the corollary.
\end{proof}

\begin{ex}\label{rmk-M2}
Take $M=N=k\ps{x}/(x^3)$, and $I=(x^2)$. In the notation of \cref{prop-0707}, we have $q_a=q_b=1$ and $r_a=r_b= d/2=1$. Hence,
$$
\cL_I(M\oplus M) =  2\cdot \cL_I(M)-1 = 3 < 2 \cdot \cL_I(M) = 4.
$$
In fact, we can explicitly write out this filtration
\[
0 \subseteq \langle  (x^2,x) \rangle  \subseteq  \langle  (x^2,x),  (0,1) \rangle  \subseteq \langle  (0,1), (1,0) \rangle (= M\oplus M)
\]
where $\langle -\rangle$ denotes the submodule of $M\oplus M$ generated by these elements. This gives a negative answer to \cite[Conjecture 6.2.2]{jiang2021}.
\end{ex}

\begin{cor}\label{cor-dedekind-quasilength}
Let $R$ be a Dedekind domain, let $I\subsetneq R$ be a nonzero ideal, and let $M$ be a finitely generated $R$-module such that $I^nM=0$ for some $n\geqslant 1$. Write $ I=\prod_{\mathfrak p\mid I}\mathfrak p^{d_{\mathfrak p}}$.
For each $\mathfrak p\mid I$, set $ r_{\mathfrak p} = \nu_{R_{\mathfrak p}}(M_{\mathfrak p}) $, and $ L_{\mathfrak p} = \ell_{R_{\mathfrak p}}(M_{\mathfrak p})$.
Then
\[
\cL_I^R(M) = \max_{\mathfrak p\mid I} \left\{ r_{\mathfrak p}, \left\lceil \frac{L_{\mathfrak p}}{d_{\mathfrak p}} \right\rceil \right\}.
\]
\end{cor}
\begin{proof}
Since $I^nM=0$ for some $n$, the $R$-module structure on $M$ factors through $R/I^n$. By the Chinese remainder theorem, $ R/I^n \cong \prod_{\mathfrak p\mid I} R/\mathfrak p^{nd_{\mathfrak p}}$, and hence $ M\cong\bigoplus_{\mathfrak p\mid I}M_{\mathfrak p} $.

We claim that
\[
\cL_I^R(M) = \max_{\mathfrak p\mid I} \cL_{IR_{\mathfrak p}}^{R_{\mathfrak p}}(M_{\mathfrak p}).
\]

Indeed, let $ 0=M_0\subseteq M_1\subseteq\cdots\subseteq M_q=M $ be an $I$-filtration. Localizing at $\mathfrak p$ gives $ 0=(M_0)_{\mathfrak p}\subseteq(M_1)_{\mathfrak p} \subseteq\cdots\subseteq(M_q)_{\mathfrak p}=M_{\mathfrak p}$.
Each nonzero factor is cyclic over $R_{\mathfrak p}$ and annihilated by
$IR_{\mathfrak p}$. After omitting repeated terms, this is an
$IR_{\mathfrak p}$-filtration of $M_{\mathfrak p}$. Thus
\[
\cL_{IR_{\mathfrak p}}^{R_{\mathfrak p}}(M_{\mathfrak p}) \leqslant \cL_I^R(M) \implies \max_{\mathfrak p\mid I} \{\cL_{IR_{\mathfrak p}}^{R_{\mathfrak p}}(M_{\mathfrak p})\} \leqslant \cL_I^R(M).
\]

Conversely, set $ q= \max_{\mathfrak p\mid I} \cL_{IR_{\mathfrak p}}^{R_{\mathfrak p}}(M_{\mathfrak p})$. For each $\mathfrak p\mid I$, choose an $IR_{\mathfrak p}$-filtration and repeat terms if necessary to achieve a chain of length $q$:
\[
0=M_{\mathfrak p,0} \subseteq M_{\mathfrak p,1} \subseteq\cdots\subseteq M_{\mathfrak p,q} =M_{\mathfrak p},
\]
where we repeat terms if the quasilength of $M_{\mathfrak p}$ is strictly smaller than $q$. Let $ M_i=\oplus_{\mathfrak p\mid I}M_{\mathfrak p,i}$. Then $ 0=M_0\subseteq M_1\subseteq\cdots\subseteq M_q=M$ is an $I$-filtration of $M$: since $ M_i/M_{i-1} \cong \bigoplus_{\mathfrak p\mid I} M_{\mathfrak p,i}/M_{\mathfrak p,i-1}$, each summand is cyclic and annihilated by $\mathfrak p^{d_{\mathfrak p}}R_{\mathfrak p}$. Since $ R/I\cong \prod_{\mathfrak p\mid I}R/\mathfrak p^{d_{\mathfrak p}}$, the direct sum above is cyclic as an $R/I$-module, hence cyclic as an $R$-module, and it is annihilated by $I$. Thus the chain $M_0\subseteq\cdots\subseteq M_q$ is an $I$-filtration of $M$, so $ \cL_I^R(M)\leqslant q$. This proves the claim.

Now, for each $\mathfrak p\mid I$, the localization $R_{\mathfrak p}$ is a discrete valuation ring and $ IR_{\mathfrak p} = \mathfrak p^{d_{\mathfrak p}}R_{\mathfrak p}$. If $M_{\mathfrak p}=0$, then both sides of the equality below are $0$; otherwise, by \cref{thm-quasilength-dvr},
\[
\cL_{IR_{\mathfrak p}}^{R_{\mathfrak p}}(M_{\mathfrak p}) = \max\left\{ \nu_{R_{\mathfrak p}}(M_{\mathfrak p}), \left\lceil \frac{\ell_{R_{\mathfrak p}}(M_{\mathfrak p})} {d_{\mathfrak p}} \right\rceil \right\}.
\]
Hence the conclusion follows.
\end{proof}

\section{Asymptotic behavior}

We now study the asymptotic behavior of quasilength under direct sums.
The main result of this section is the following.

\begin{thm}\label{qsl-thm-EquivalenceDimOne}
\ThmDim
\end{thm}

For the proof, it is convenient to isolate the uniform property that
we need.

\begin{defn}\label{def-uniform-asymptotic}
Let $(A,\mm_A)$ be a noetherian local ring. We say that $A$ satisfies \emph{uniform asymptotic additivity} if there exists a constant $C>0$ such that
\[
\cL_J^A(N^{\oplus n}) \geqslant C n\,\cL_J^A(N)
\]
for every ideal $J\subseteq A$, every finitely generated $A$-module $N$ of finite $J$-quasilength, and every positive integer $n$.
\end{defn}

Using this definition we can also state \cref{qsl-thm-EquivalenceDimOne} as follows:
\begin{thm}
    A noetherian local ring of dimension $1$ satisfies uniform asymptotic additivity.
\end{thm}

We first record several permanence properties.

\begin{lem}\label{lem-restriction-scalars-quasilength}
Let $A\to S$ be a module-finite extension, and suppose that $S$ can be generated by $t$ elements as an $A$-module. Let $J\subseteq A$ be an ideal, and let $N$ be a finitely generated $S$-module of finite $JS$-quasilength. Then
\[
\cL_{JS}^S(N) \leqslant \cL_J^A(N) \leqslant t\cdot\cL_{JS}^S(N).
\]
\end{lem}

\begin{proof}
Given a $J$-filtration of $N$ as an $A$-module, taking the $S$-span of each term and deleting repetitions gives a $JS$-filtration of $N$. Hence $ \cL_{JS}^S(N)\leqslant \cL_J^A(N)$. Conversely, every cyclic $S/JS$-module is generated by at most $t$ elements as an $A/J$-module. Thus each factor of a $JS$-filtration can be refined into at most $t$ cyclic $A/J$-factors. Therefore $ \cL_J^A(N)\leqslant t\,\cL_{JS}^S(N)$.
\end{proof}

\begin{lem}\label{lem-uniform-products}
Let $ S=A_1\times\cdots\times A_r $ be a finite product of noetherian local rings. Suppose that each $A_i$ satisfies uniform asymptotic additivity with constant $C_i$. Then for every ideal $ J\subseteq S $, every finitely generated $S$-module $ M $ of finite $J$-quasilength, and every positive integer $n$, we have
\[
\cL_J^S(M^{\oplus n}) \geqslant C_Sn\,\cL_J^S(M),
\]
where $ C_S=\min_i \set{C_i}$.
\end{lem}

\begin{proof}
Note that we have $J=J_1\times \cdots\times J_r$ where $J_i$ is an ideal of $A_i$ and $M=M_1\times \cdots\times M_r$ where $M_i$ is a module over $A_i$. We have $ \cL_J^S(M) = \max_i\set{\cL_{J_i}^{A_i}(M_i)}$. Indeed, projecting a $J$-filtration to each component and deleting repetitions gives the inequality ``$\geqslant$,'' while filtrations of the components can be combined to give the reverse inequality. Similarly, we have $ \cL_J^S(M^{\oplus n}) = \max_i \set{\cL_{J_i}^{A_i}(M_i^{\oplus n})}$. Consequently,
\begin{align*}
\cL_J^S(M^{\oplus n}) &\geqslant \max_i \left\{ C_in\,\cL_{J_i}^{A_i}(M_i) \right\}\\
&\geqslant C_Sn\cdot \max_i\set{\cL_{J_i}^{A_i}(M_i)}\\
&= C_Sn\cdot\cL_J^S(M).
\end{align*}
\end{proof}

\begin{prop}\label{prop-uniform-nilpotents}
Let $(A,\mm_A)$ be a noetherian local ring and let $I\subseteq A$ be a nilpotent ideal. If $A/I$ satisfies uniform asymptotic additivity, then so does $A$.
\end{prop}
\begin{proof}
Let $e>0$ be an integer such that $I^e=0$, and let $C_0>0$ be a uniform constant for $A/I$.

Let $J\subseteq A$ be an ideal, let $M$ be a finitely generated $A$-module of finite $J$-quasilength, and let $n$ be a positive integer. Consider the filtration $ 0=I^eM \subseteq I^{e-1}M \subseteq\cdots\subseteq I M \subseteq M$ whose factors are $M_j=I^jM/I^{j+1}M$ for $0\leqslant j< e$.

Each $M_j$ is naturally an $A/I$-module. So  $ \cL_J^A(M_j) = \cL_{\bar J}^{A/I}(M_j)$, where $ \bar J=J(A/I)$.

Let $ r= \max_{0\leqslant j<e}\set{\nu_A(I^j)}$. Since $I^j$ can be generated by at most $r$ elements, there is a surjection $ M^{\oplus r}\twoheadrightarrow M_j$. Hence
\begin{align*}
r\cdot\cL_J^A(M^{\oplus n}) & \geqslant \cL_J^A((M^{\oplus r})^{\oplus n})\\
& \geqslant \cL_{\bar J}^{A/I}(M_j^{\oplus n})\\
&\geqslant C_0n\cdot\cL_{\bar J}^{A/I}(M_j).
\end{align*}
Therefore
\[
\cL_J^A(M^{\oplus n}) \geqslant \frac{C_0}{r}n\cdot \max_j\set{\cL_{\bar J}^{A/I}(M_j)}.
\]

On the other hand, subadditivity gives
\[
\cL_J^A(M) \leqslant \sum_{j=0}^{e-1}\cL_J^A(M_j) \leqslant e\cdot\max_j\set{\cL_{\bar J}^{A/I}(M_j)}.
\]
Thus
\[
\cL_J^A(M^{\oplus n}) \geqslant \frac{C_0}{er} n\cdot\cL_J^A(M).
\]
\end{proof}

The next proposition is the main quantitative reduction.

\begin{prop}\label{prop-uniform-conductor}
Let $(A,\mm_A)$ be a one-dimensional noetherian local ring and let $ A\hookrightarrow S$ be a module-finite extension. Let $ \mfc=\set{a\in A\mid aS\subseteq A} $ be the conductor, and suppose that either $\mfc=A$ or $\mfc$ is $\mm_A$-primary. Suppose that there exists a constant $C_S>0$ such that, for every nonzero proper ideal $J\subseteq A$, every finitely generated $S$-module $N$ of finite $JS$-quasilength, and every positive integer $n$,
\[
\cL_{JS}^S(N^{\oplus n}) \geqslant C_Sn\cdot\cL_{JS}^S(N).
\]
Then $A$ satisfies uniform asymptotic additivity.
\end{prop}

\begin{proof}
The cases $J=A$ and $J=0$ are immediate. Indeed, if $J=A$, then the only module of finite $J$-quasilength is $0$. If $J=0$, then $\cL_0^A(N)=\nu_A(N)$, and, since $A$ is local, $ \cL_0^A(N^{\oplus n}) = n\cdot\cL_0^A(N)$.

We may therefore assume that $J$ is nonzero and proper. Let $N$ be a finitely generated $A$-module of finite $J$-quasilength, and let $ M=S\otimes_A N$. Since $S$ is generated by $t:=\nu_A(S)$ elements over $A$, there is a surjection $ N^{\oplus t}\twoheadrightarrow M$. Hence, using \cref{lem-restriction-scalars-quasilength}, $ t\cdot\cL_J^A(N^{\oplus n}) \geqslant \cL_{JS}^S(M^{\oplus n})$.
By hypothesis, the second term is no less than $ C_S n\cdot\cL_{JS}^S(M)$, and hence
\begin{equation}\label{eq1}
\cL_J^A(N^{\oplus n}) \geqslant \frac{C_S}{t} n\cdot\cL_{JS}^S(M).
\end{equation}
We also have
\begin{equation}\label{eq2}
     \cL_J^A(N^{\oplus n}) \geqslant \nu_A(N^{\oplus n}) = n\nu_A(N).
\end{equation}

We now bound $\cL_J^A(N)$ in terms of the two quantities appearing in \eqref{eq1} and \eqref{eq2}. Choose generators $c_1,\ldots,c_s$ of $\mfc$ where $s:=\nu_A(\mfc)$. For each $i$, there is an $A$-linear map $ M=S\otimes_AN\to N $ defined by $ u\otimes x\mapsto c_iux$. This is well-defined because $c_iS\subseteq A$. Taking the sum of these maps gives a surjection $ M^{\oplus s}\twoheadrightarrow \mfc N$.
Therefore, by \cref{lem-restriction-scalars-quasilength},
\begin{equation}\label{eq3}
\cL_J^A(\mfc N) \leqslant s\cdot\cL_J^A(M) \leqslant st\cdot\cL_{JS}^S(M).
\end{equation}

From $ 0\to\mfc N\to N\to N/\mfc N\to0$ we have $ \cL_J^A(N) \leqslant \cL_J^A(\mfc N) + \cL_J^A(N/\mfc N)$. Since $N/\mfc N$ is an $A/\mfc$-module, $ \cL_J^A(N/\mfc N) \leqslant \ell_A(N/\mfc N) \leqslant a\cdot\nu_A(N)$, where $a:=\max\set{1,\ell_A(A/\mfc)}$.
Together with \eqref{eq3}, this gives
\begin{equation}\label{eq4}
\cL_J^A(N) \leqslant st\cdot\cL_{JS}^S(M) + a\cdot\nu_A(N).
\end{equation}

Temporarily write $ X=\cL_{JS}^S(M),  Y=\nu_A(N)$. By \eqref{eq1} and \eqref{eq2},
\[
\cL_J^A(N^{\oplus n}) \geqslant n\max\left\{ \frac{C_S}{t}X,Y \right\} \geqslant \frac n2 \left( \frac{C_S}{t}X+Y \right).
\]
By \eqref{eq4}, $ stX+aY\geqslant \cL_J^A(N)$. Hence
\[
\cL_J^A(N^{\oplus n}) \geqslant \frac12 \min\left\{ \frac{C_S}{st^2}, \frac1a \right\} n\,\cL_J^A(N).
\]
The constant on the right depends only on the extension
$A\subseteq S$.
\end{proof}

\begin{prop}\label{prop-uniform-minimal-primes}
Let $(A,\mm_A)$ be a one-dimensional reduced noetherian local ring with minimal primes $ P_1,\ldots,P_r$. If each $A/P_i$ satisfies uniform asymptotic additivity, then so does $A$.
\end{prop}
\begin{proof}
Let $ S=\prod_{i=1}^r A/P_i$. Since $A$ is reduced, the natural map $ A\hookrightarrow S$ is injective, and $S$ is module-finite over $A$. Let $ \mfc=\ann_A(S/A)$ be the conductor. After localizing at any minimal prime of $A$, the map $A\to S$ becomes an isomorphism. Since $\dim A=1$, it follows that $ \supp_A(S/A)\subseteq\{\mm_A\}$. Hence either $S=A$, or $\mfc$ is $\mm_A$-primary. By \cref{lem-uniform-products}, the required uniform inequality holds over $S$, with a constant depending only on the finitely many rings $A/P_i$. The conclusion now follows from \cref{prop-uniform-conductor}.
\end{proof}

We next deal with the domain case.

\begin{lem}\label{lem-uniform-dedekind}
Let $B$ be a Dedekind domain, let $0\neq J\subseteq B$ be a proper ideal, and let $N$ be a finitely generated $B$-module of finite $J$-quasilength. Then for every positive integer $n$,
\[
\cL_J^B(N^{\oplus n}) \geqslant \frac n2\,\cL_J^B(N).
\]
\end{lem}

\begin{proof}
Write $ J=\prod_{\mathfrak p\mid J}\mathfrak p^{d_{\mathfrak p}}$. For each $\mathfrak p\mid J$, set $ r_{\mathfrak p} = \nu_{B_{\mathfrak p}}(N_{\mathfrak p})$, $ L_{\mathfrak p} = \ell_{B_{\mathfrak p}}(N_{\mathfrak p})$, and $ b_{\mathfrak p} = \left\lceil \frac{L_{\mathfrak p}}{d_{\mathfrak p}} \right\rceil $.
By \cref{cor-dedekind-quasilength}, $ \cL_J^B(N) = \max_{\mathfrak p\mid J} \{r_{\mathfrak p},b_{\mathfrak p}\}$. Similarly, $ \cL_J^B(N^{\oplus n}) = \max_{\mathfrak p\mid J} \left\{ nr_{\mathfrak p}, \left\lceil \frac{nL_{\mathfrak p}}{d_{\mathfrak p}} \right\rceil \right\}$.

Choose $\mathfrak p_0\mid J$ such that $ \cL_J^B(N) = \max\set{r_{\mathfrak p_0},b_{\mathfrak p_0}}$. If $r_{\mathfrak p_0}\geqslant b_{\mathfrak p_0}$, then
\[
\cL_J^B(N^{\oplus n}) \geqslant nr_{\mathfrak p_0} = n\cL_J^B(N).
\]
Otherwise, $b_{\mathfrak p_0}>r_{\mathfrak p_0}$. Since $N_{\mathfrak p_0}\neq0$, we have $r_{\mathfrak p_0}\geqslant1$, and hence $b_{\mathfrak p_0}\geqslant2$. Therefore
\[
\frac{L_{\mathfrak p_0}}{d_{\mathfrak p_0}} > b_{\mathfrak p_0}-1 \geqslant \frac{b_{\mathfrak p_0}}2.
\]
Thus
\[
\cL_J^B(N^{\oplus n}) \geqslant \left\lceil \frac{nL_{\mathfrak p_0}}{d_{\mathfrak p_0}} \right\rceil \geqslant \frac n2 b_{\mathfrak p_0} = \frac n2\cL_J^B(N).
\]
\end{proof}

\begin{prop}\label{prop-uniform-complete-domain}
Every complete one-dimensional noetherian local domain satisfies
uniform asymptotic additivity.
\end{prop}

\begin{proof}
Let $(A,\mm_A)$ be such a domain, and let $B$ be the normalization of $A$. Since $A$ is complete, $B$ is module-finite over $A$. Moreover, $B$ is a semilocal Dedekind domain.

Let $ \mfc=\{a\in A\mid aB\subseteq A\} $ be the conductor. Since $B$ is finite over the domain $A$, the conductor contains a nonzero element. Since $\dim A=1$, every nonzero proper ideal of $A$ is $\mm_A$-primary. Thus $\mfc$ is either $A$ or $\mm_A$-primary.

If $0\neq J\subseteq A$ is a proper ideal of $A$, then $JB$ is a nonzero proper ideal of $B$. By \cref{lem-uniform-dedekind}, $ \cL_{JB}^B(N^{\oplus n}) \geqslant \frac n2\,\cL_{JB}^B(N) $ for every finitely generated $B$-module $N$ of finite $JB$-quasilength and every positive integer $n$. Therefore \cref{prop-uniform-conductor} applies and proves the result.
\end{proof}

\begin{prop}\label{prop-uniform-complete-local}
Every complete one-dimensional noetherian local ring satisfies
uniform asymptotic additivity.
\end{prop}

\begin{proof}
Let $(A,\mm_A)$ be a complete one-dimensional noetherian local ring, and let $\mfn$ be its nilradical. Then $A/\mfn$ is again complete. The ring $A/\mfn$ is reduced. Let $ P_1,\ldots,P_r $ be its minimal primes. Each $ (A/\mfn)/P_i $ is a complete one-dimensional local domain, so it satisfies uniform asymptotic additivity by \cref{prop-uniform-complete-domain}. Hence \cref{prop-uniform-minimal-primes} shows that $A/\mfn$ satisfies uniform asymptotic additivity. Finally, $\mfn$ is nilpotent because $A$ is noetherian. Thus \cref{prop-uniform-nilpotents} gives the result for $A$.
\end{proof}

\begin{lem}\label{lem-uniform-completion-domain}
Let $(A,\mm_A)$ be a one-dimensional noetherian local domain. Then $A$ satisfies uniform asymptotic additivity.
\end{lem}

\begin{proof}
By \cref{prop-uniform-complete-local}, the completion $\widehat A$ satisfies uniform asymptotic additivity. Let $C>0$ be a corresponding constant. Fix an ideal $J\subseteq A$, an $A$-module $N$ of finite $J$-quasilength, and a positive integer $n$.

If $J=A$, then $N=0$, so there is nothing to prove. If $J=0$, then $ \cL_0^A(N)=\nu_A(N) $ and hence $ \cL_0^A(N^{\oplus n}) = n\,\cL_0^A(N)$.

Suppose that $ J$ is a nonzero proper ideal of $A$. Since $A$ is a one-dimensional local domain, $J$ is $\mm_A$-primary. Some power of $J$ kills $N$, so $N$ has finite length. For finite-length $A$-modules, quasilength is unchanged by completion: $\cL_J^A(N)=\cL_{J\widehat{A}}^{\widehat{A}}(N)$. Therefore
\[
\cL_J^A(N^{\oplus n}) \geqslant Cn\,\cL_J^A(N).
\]
\end{proof}\vspace*{-25pt}

\begin{proof}[Proof of \cref{qsl-thm-EquivalenceDimOne}]
The upper bound $ \cL_I(M^{\oplus n}) \leqslant n\cL_I(M) $ follows immediately from the subadditivity of quasilength. We prove the lower bound. First suppose that $R$ is reduced, and let $ P_1,\ldots,P_r $ be its minimal primes. Each $R/P_i$ is a one-dimensional noetherian local domain, so it satisfies uniform asymptotic additivity by \cref{lem-uniform-completion-domain}. Hence \cref{prop-uniform-minimal-primes} shows that $R$ satisfies uniform asymptotic additivity. For a general $R$, let $\mfn$ be its nilradical. The quotient $R/\mfn$ is reduced and one-dimensional, so the reduced case shows that it satisfies uniform asymptotic additivity. Since $\mfn$ is nilpotent, \cref{prop-uniform-nilpotents} shows that $R$ also satisfies uniform asymptotic additivity.
\end{proof}
\newpage

\bibliography{size_updated}

@article{Hochster2009,
author = {Hochster, Melvin and Huneke, Craig},
doi = {10.1016/j.jalgebra.2008.11.016},
issn = {0021-8693},
journal = {Journal of Algebra},
month = nov,
number = {9},
pages = {3170--3193},
publisher = {Elsevier Inc.},
title = {{Quasilength, latent regular sequences, and content of local cohomology}},
url = {https://doi.org/10.1016/j.jalgebra.2008.11.016},
volume = {322},
year = {2009}
}

@article{Hochster2017,
archivePrefix = {arXiv},
arxivId = {1609.07017},
author = {Hochster, Melvin and Zhang, Wenliang},
doi = {10.1090/tran/7226},
eprint = {1609.07017},
issn = {1088-6850},
journal = {Transactions of the American Mathematical Society},
month = nov,
pages = {7789--7814},
title = {{Content of local cohomology, parameter ideals, and robust algebras}},
url = {https://doi.org/10.1090/tran/7226},
year = {2018},
volume={370},
number={11}
}

@article{Swanson2000,
author = {Swanson, Irena},
doi = {10.1007/s002090050007},
issn = {0025-5874},
journal = {Mathematische Zeitschrift},
month = aug,
number = {4},
pages = {755--775},
title = {{Linear equivalence of ideal topologies}},
url = {https://doi.org/10.1007/s002090050007},
volume = {234},
year = {2000}
}

@unpublished{hochster2026,
    author = {Hochster, Mel and Jiang, Zhan},
    title = {{Quasilength and size of ideals in regular rings}},
    note = {In preparation},
    year = {2027} 
}

@phdthesis{jiang2021,
  title={{Test elements, analogues of tight closure, and size for ideals}},
  author={Jiang, Zhan},
  year={2021},
  school={University of Michigan},
  type={{Ph.D. Thesis}},
  url={https://hdl.handle.net/2027.42/170044},
}

@article{hochster2002comparison,
  title={{Comparison of symbolic and ordinary powers of ideals}},
  author={Hochster, Melvin and Huneke, Craig},
  journal={Inventiones mathematicae},
  volume={147},
  number={2},
  pages={349--369},
  month=feb,
  doi={10.1007/s002220100176},
  url={https://doi.org/10.1007/s002220100176},
  archivePrefix={arXiv},
  eprint={math/0211174},
  primaryClass={math.AC},
  year={2002}
}

@article{schenzel1985symbolic,
  title={{Symbolic powers of prime ideals and their topology}},
  author={Schenzel, Peter},
  journal={Proceedings of the American Mathematical Society},
  volume={93},
  number={1},
  pages={15--20},
  year={1985},
  doi={10.2307/2044544},
  url={https://doi.org/10.2307/2044544}
}

@article{schenzel1986finiteness,
  title={{Finiteness of relative Rees rings and asymptotic prime divisors}},
  author={Schenzel, Peter},
  journal={Mathematische Nachrichten},
  volume={129},
  number={1},
  pages={123--148},
  year={1986},
  doi={10.1002/mana.19861290112},
  url={https://doi.org/10.1002/mana.19861290112}
}

@article{hartshorne1970affine,
  title={{Affine duality and cofiniteness}},
  author={Hartshorne, Robin},
  journal={Inventiones mathematicae},
  volume={9},
  number={2},
  pages={145--164},
  year={1970},
  publisher={Springer},
  doi={10.1007/BF01404554},
  url={https://doi.org/10.1007/BF01404554}
}

@article{huneke2015uniform,
  title={{Uniform symbolic topologies and finite extensions}},
  author={Huneke, Craig and Katz, Daniel and Validashti, Javid},
  journal={Journal of Pure and Applied Algebra},
  volume={219},
  number={3},
  pages={543--550},
  year={2015},
  publisher={Elsevier},
  doi={10.1016/j.jpaa.2014.05.012},
  url={https://doi.org/10.1016/j.jpaa.2014.05.012},
  note={Corrigendum: Journal of Pure and Applied Algebra 225 (2021), no. 6, article 106587; doi: 10.1016/j.jpaa.2020.106587}
}

@article{verma1988symbolic,
  title={{On the symbolic topology of an ideal}},
  author={Verma, Jugal Kishore},
  journal={Journal of Algebra},
  volume={112},
  number={2},
  pages={416--429},
  year={1988},
  publisher={Elsevier},
  doi={10.1016/0021-8693(88)90099-3},
  url={https://doi.org/10.1016/0021-8693(88)90099-3}
}

@book{zariski1951theory,
  title={{Theory and applications of holomorphic functions on algebraic varieties over arbitrary ground fields}},
  author={Zariski, Oscar},
  number={5},
  year={1951},
  publisher={American Mathematical Society}, 
  series={Memoirs of the American Mathematical Society},
  doi={10.1090/memo/0005},
  url={https://doi.org/10.1090/memo/0005}
}
\bibliographystyle{amsalpha}

\end{document}